\documentclass[11pt,a4paper,reqno]{amsart}
\usepackage[T1]{fontenc}
\usepackage[utf8]{inputenc}
\usepackage{lmodern}
\usepackage{amsmath,amssymb,mathtools,mathrsfs}
\usepackage{microtype}
\usepackage[a4paper,margin=27mm]{geometry}
\usepackage{xcolor}
\usepackage[numbers,square]{natbib}
\usepackage[colorlinks=true,allcolors=blue!50!black,pdfencoding=auto]{hyperref}
\usepackage{doi}
\usepackage{bookmark}
\hypersetup{pdftitle={The Long-Time Behavior of Symmetric Markov Processes I: Stochastic Completeness},pdfsubject={Direct truncation, stochastic completeness, and volume growth},pdfauthor={Yanlong Ding, Xueping Huang, Shiping Liu, Chiyu Zhou}}
\allowdisplaybreaks[1]
\theoremstyle{plain}
\newtheorem{theorem}{Theorem}[section]
\newtheorem{lemma}[theorem]{Lemma}
\newtheorem{proposition}[theorem]{Proposition}
\newtheorem{corollary}[theorem]{Corollary}
\theoremstyle{definition}

\newtheorem{example}[theorem]{Example}
\theoremstyle{remark}

\numberwithin{equation}{section}
\makeatletter
\renewcommand{\@biblabel}[1]{#1.}
\makeatother
\newcommand{\E}{\mathcal E}
\newcommand{\F}{\mathcal F}
\newcommand{\Lip}{\operatorname{Lip}}
\renewcommand{\Cap}{\operatorname{Cap}}
\newcommand{\supp}{\operatorname{supp}}
\newcommand{\dd}{\,\mathrm d}
\newcommand{\ind}{\mathbf 1}

\newcommand{\la}{\langle}
\newcommand{\ra}{\rangle}
\title{Analysis of Dirichlet Forms I: Stochastic Completeness}
\author{Yanlong Ding}
\address{\textnormal{Yanlong Ding:}\endgraf\nobreak\indent School of Mathematical Sciences, University of Science and Technology of China, Hefei 230026, China.}
\email{dylustc@mail.ustc.edu.cn}

\author{Xueping Huang}
\address{\textnormal{Xueping Huang:}\endgraf\nobreak\indent School of Mathematics and Statistics, Nanjing University of Information Science and
Technology, Nanjing 210044, China.}
\email{hxp@nuist.edu.cn}

\author{Shiping Liu}
\address{\textnormal{Shiping Liu:}\endgraf\nobreak\indent School of Mathematical Sciences, University of Science and Technology of China, Hefei 230026, China.}
\email{spliu@ustc.edu.cn}

\author{Chiyu Zhou}
\address{\textnormal{Chiyu Zhou:}\endgraf\nobreak\indent School of Mathematical Sciences, University of Science and Technology of China, Hefei 230026, China.}
\email{dovong@mail.ustc.edu.cn}
\date{November 29, 2026}
\subjclass[2020]{Primary 31C25, 60J25; Secondary 60J76, 60J27}
\keywords{Dirichlet forms, stochastic completeness, capacity growth}
\begin{document}
\begin{abstract}
We prove an integral criterion in terms of the capacities of balls for stochastic
completeness of symmetric regular Dirichlet forms with zero killing measure.
By comparing capacity with volume, we recover the volume growth criteria of
Grigor'yan
for complete Riemannian manifolds and Folz for weighted graphs. The proof is
purely analytic. The main new tool is a capacitary estimate for truncated
resolvent.
\end{abstract}
\maketitle
\enlargethispage{4pt}

\section{Introduction}\label{sec:introduction}

The notion of stochastic completeness originates in the study of Brownian
motion and the heat equation on Riemannian manifolds by  Gaffney \cite{Gaf59}. A manifold is
stochastically complete if Brownian motion has infinite lifetime almost
surely, or, equivalently, if its minimal heat semigroup preserves constants.
 Azencott \cite{Azencott} constructed complete manifolds on which Brownian
motion can escape to infinity in finite time. This distinction led to
the search for geometric and analytic criteria for stochastic completeness. Azencott \cite{Azencott}, Yau \cite{Yau78} and
Hsu \cite{Hsu89} obtained  sufficient conditions in terms of curvature
bounds. Volume growth provides another geometric criterion.
Specifically, Grigor'yan \cite{Grigoryan86,Grigoryan} proved stochastic
completeness of a complete Riemannian manifold if, for some point $o$,
\begin{equation}\label{eq:riemannian-volume-condition}
 \int_1^\infty\frac{r\dd r}{\log(e+V_r(o))}=\infty,
\end{equation}
where $V_r(o)$ denotes the volume of the geodesic ball of radius $r$ centered at $o$.
For example, this condition holds if $V_r(o)\le\exp(Cr^2)$ for all sufficiently large $r$.


Dirichlet forms provide a common framework for studying stochastic completeness
on general state spaces.
Sturm \cite{Sturm} extended Grigor'yan's
criterion to strongly local Dirichlet forms. For pure jump forms, Masamune and
Uemura \cite{MU} obtained stochastic completeness under subexponential volume
growth and a uniform bound on the truncated second moment of the jump kernel.
Grigor'yan, Huang and Masamune \cite{GHM} relaxed the volume condition to allow
exponential growth under an adapted metric. Shiozawa \cite{Shiozawa2015} obtained a
criterion for stochastic completeness of symmetric regular Dirichlet forms in terms of
volume growth and suitable energy bounds.
Masamune, Uemura and Wang \cite{MUW} established volume-growth criteria for
symmetric regular Dirichlet forms with both strongly local and jump parts.

On weighted graphs, Folz \cite{Folz} obtained the volume growth criterion
by comparison with a metric graph, and Huang \cite{HuangVolume} gave
an analytic proof. Huang, Keller and Schmidt \cite{HKS} extended the
criterion to intrinsic pseudometrics with finite balls. For a locally
finite graph with a complete intrinsic path metric, Gu, Hao, Huang and
Sun \cite[Theorem~1.1]{GHHS} showed that the volume in
\eqref{eq:riemannian-volume-condition} can be replaced by the capacity of the
ball to infinity.

In this paper, we extend this capacity criterion to general symmetric regular Dirichlet forms with
zero killing measure.

\subsection{Main results}

Let $X$ be a locally compact Hausdorff space, which is second-countable, and let
$\mu$ be a nonzero Radon measure with full support. Let $(\E,\F)$ be a
symmetric regular Dirichlet form on $L^2(X,\mu)$ with zero killing
measure. We use the Beurling--Deny decomposition
\cite[Lemma~4.5.4]{FOT},
\begin{equation*}
 \E(u,v)=\int_X\dd\Gamma^c(u,v)
  +\frac12\iint_{X\times X\setminus\mathrm{diag}}
       (\widetilde u(x)-\widetilde u(y))
       (\widetilde v(x)-\widetilde v(y))J(dx,dy),
\end{equation*}
where \(\Gamma^c(u,v)\) is the mutual energy measure of the strongly
local part, \(J\) is the symmetric jump measure, and \(\widetilde u\)
is a quasi-continuous representative of \(u\). The form is called \emph{stochastically complete} if \(P_t1=1\) \(\mu\)-almost everywhere for every \(t>0\).

Let \(\rho:X\to[0,\infty)\) be a continuous function and set
\[
 B_r(\rho)=\{x\in X:\rho(x)<r\},\qquad V_r(\rho)=\mu(B_r(\rho)).
\]
We refer to $\rho$ as a \emph{radial function}. For a metric space $X$ with the metric $d(\cdot,\cdot)$, the typical choice is $d(o,\cdot)$ for some point $o\in X$. 
Write \(\Lip_c([0,\infty))\) for the compactly supported Lipschitz
functions on the closed half-line. We assume throughout that
\begin{equation}\tag{R.1}\label{eq:radial-domain}
 \chi\circ\rho\in\F\qquad
       \text{for every }\chi\in\Lip_c([0,\infty)).
\end{equation}
This condition gives \(V_r(\rho)<\infty\) for every finite \(r\) and
\(\rho\in\F_{\mathrm{loc}}\) (Section~\ref{sec:common}).
We also use the following radial energy bounds
\begin{equation}\tag{R.2}\label{eq:radial-capped}
 \Gamma^c(\rho)\le M_c\mu,\qquad
 \int_X(1\wedge|\rho(x)-\rho(y)|^2)J(dx,dy)\le M_j\mu(dx),
\end{equation}
for some finite \(M_c,M_j\ge0\). 

Taking \(\rho\) to be the intrinsic distance from a fixed point,
Sturm \cite{Sturm} extended Grigor'yan's volume growth criterion to strongly
local Dirichlet spaces, which
satisfy \eqref{eq:radial-domain} and \eqref{eq:radial-capped}
under his assumptions.  For pure jump processes on metric spaces with compact closed balls,
Grigor'yan, Huang and Masamune \cite[Theorem~1.3]{GHM}
proved stochastic completeness under the jump bound in
\eqref{eq:radial-capped}, with \(|\rho(x)-\rho(y)|\) replaced
by the metric distance \(d(x,y)\), provided that
\(\liminf_{r\to\infty}\log V_r(\rho)/(r\log r)<1/2\).

For a Borel set \(K\subset X\), the zero-order capacity is
\begin{equation*}
 \Cap_0^{\E}(K)
 :=\inf\{\E(u,u):u\in\F,\ \widetilde u\ge1\text{ q.e. on }K\}.
\end{equation*}
Here q.e. means outside a set of zero \(1\)-capacity.  Assumption~\eqref{eq:radial-domain} ensures that every \(B_r(\rho)\) of finite radius has
finite capacity. The following theorem is the main result of this paper.

\begin{theorem}\label{thm:full-capacity}
Let $X$ be a second-countable locally compact Hausdorff space,
$\mu$ a nonzero Radon measure on $X$ with full support, and
$(\E,\F)$ a symmetric regular Dirichlet form on $L^2(X,\mu)$
with zero killing measure. Assume \eqref{eq:radial-domain}
and \eqref{eq:radial-capped}. If
\begin{equation}\label{eq:an-capacity-condition}
 \int_1^\infty\frac{r\dd r}{\log(e+\Cap_0^{\E}(B_r(\rho)))}=\infty,
\end{equation}
then the semigroup is stochastically complete.
\end{theorem}
A cutoff equal to one on \(B_r(\rho)\) and zero off \(B_{2r}(\rho)\) gives
\(\Cap_0^{\E}(B_r(\rho))\le C V_{2r}(\rho)\) for \(r\ge1\).
Thus the volume condition \eqref{eq:volume-condition}
implies \eqref{eq:an-capacity-condition}. 
Corollary~\ref{cor:volume} recovers Grigor'yan's volume growth criterion for stochastic completeness.
\begin{corollary}\label{cor:volume}
Let $X$ be a second-countable locally compact Hausdorff space,
$\mu$ a nonzero Radon measure on $X$ with full support, and
$(\E,\F)$ a symmetric regular Dirichlet form on $L^2(X,\mu)$
with zero killing measure. Assume \eqref{eq:radial-domain}
and \eqref{eq:radial-capped}. If
\begin{equation}\label{eq:volume-condition}
 \int_1^\infty\frac{r\dd r}{\log(e+V_r(\rho))}=\infty,
\end{equation}
then the semigroup is stochastically complete.
\end{corollary}

We emphasize that assumption~\eqref{eq:radial-capped} cannot, in general,
be omitted from our capacity criterion; see Example~\ref{ex:radial-domain}.

\subsection*{Disclosure of AI assistance}
Generative artificial-intelligence tools were used to develop the
proofs and assist with exposition. The authors take responsibility
for the mathematical content and its verification.
      

\section{Setting}\label{sec:setting}
\subsection{Dirichlet form}
Let \(X\) be a second-countable locally compact Hausdorff space and
\(\mu\) a nonzero Radon measure with full support. Let \((\E,\F)\) be a regular symmetric Dirichlet form on \(L^2(X,\mu)\) with zero killing measure.
We first recall some standard facts about regular Dirichlet forms; see \cite[Chapters~3--5]{FOT}.

By the Beurling--Deny decomposition \cite[Lemma~4.5.4]{FOT}, $\E$ has the following expression:
\begin{equation*}
 \begin{aligned}
  \E(f,g)&=\E^c(f,g)+\E^j(f,g),\qquad
  \E^c(f,g)=\int_X\dd\Gamma^c(f,g),\\
  \E^j(f,g)&=\frac12\iint
  (\widetilde f(x)-\widetilde f(y))(\widetilde g(x)-\widetilde g(y))J(\dd x,\dd y).
 \end{aligned}
\end{equation*}
Here \(\widetilde f\) and \(\widetilde g\) are quasi-continuous
representatives of \(f\) and \(g\). The measure \(J\) is a symmetric Radon measure off the diagonal, and
\(\Gamma^c(f)=\Gamma^c(f,f)\) is the strongly local energy measure.
We write \(\E(f)=\E(f,f)\).

For a symmetric Borel set
$S\subseteq X\times X$ and $u\in\F$, define
\begin{equation}\label{eq:energy-measure}
 \Gamma_S(u)(dx)=\Gamma^c(u)(dx)
 +\frac12\int_X\ind_S(x,y)(\widetilde u(x)-\widetilde u(y))^2J(\dd x,\dd y).
\end{equation}
For $u\in\F$ and any nonnegative measurable function $w$, symmetry of $J$ gives
\begin{equation*}
 \begin{aligned}
 \int_Xw\dd\Gamma(u)&=\int_Xw\dd\Gamma^c(u)+\frac12\iint\frac{w(x)+w(y)}2(\widetilde u(x)-\widetilde u(y))^2J(\dd x,\dd y).
 \end{aligned}
\end{equation*}
The integrals could be taken $+\infty$.
Write $\E_S(u)=\Gamma_S(u)(X)$ and define the bilinear pairing $\E_S(u,v)$ by
polarization. We omit the subscript when
$S=X\times X$, and write $\E_{\le1},\Gamma_{\le1}$ when
$S=\{(x,y)\in X\times X:|\rho(x)-\rho(y)|\le1\}$.

A function \(u\) belongs to \(\F_{\mathrm{loc}}\) if, on every
relatively compact open set, it agrees \(\mu\)-a.e. with a function in
\(\F\).  For \(u\in\F_{\mathrm{loc}}\), take an increasing exhaustion
\((U_n)\) of \(X\) by relatively compact open sets and choose
\(u_n\in\F\) with \(u_n=u\) \(\mu\)-a.e. on \(U_n\). The standard
monotone approximation defines
\[
 \Gamma^c(u)(A)
 =\lim_{n\to\infty}\Gamma^c(u_n)(A\cap U_n)
 \qquad(A\subset X\text{ Borel}).
\]

We list some properties about the local energy measures.
\begin{enumerate}
  \item For any polar set \(N\) and \(f,g\in\F_{\mathrm{loc}}\),
  \begin{equation*}
    J(N\times X)=J(X\times N)=0,\qquad\Gamma^c(f,g)(N)=0,
  \end{equation*}
 \item For every \(f\in\F_{\mathrm{loc}}\) and every Lebesgue-null
 set \(N\subset\mathbb R\),
 \(\Gamma^c(f)(\{\widetilde f\in N\})=0\).
 \item For locally bounded \(f,g,h\in\F_{\mathrm{loc}}\) and
 \(\Phi:\mathbb R\to\mathbb R\) Lipschitz with \(\Phi(0)=0\), the product and chain
 rules give the following identities of measures
 \[
 \begin{aligned}
  \dd\Gamma^c(fg,h)
    &=\widetilde f\,\dd\Gamma^c(g,h)
      +\widetilde g\,\dd\Gamma^c(f,h),\\
  \dd\Gamma^c(\Phi\circ f,h)
    &=\Phi'(\widetilde f)\,\dd\Gamma^c(f,h).
 \end{aligned}
 \]
\end{enumerate}

For \(\beta>0\), define the shifted form on \(\F\) by
\begin{equation}\label{eq:shifted-form}
 \E_\beta(f,g)=\E(f,g)+\beta\la f,g\ra_{L^2(X,\mu)},\qquad
 \E_\beta(f)=\E_\beta(f,f).
\end{equation}
For Borel \(K\subset X\), define the \emph{\(\beta\)-capacity} by
\begin{equation}\label{eq:capacity-definition-setting}
 \Cap_\beta^{\E}(K)
 =\inf\bigl\{\E_\beta(\eta):\eta\in\F,\
       \widetilde\eta\ge1\text{ q.e. on }K\bigr\}.
\end{equation}

\subsection{Semigroup}\label{subsec:semigroup}
We recall several standard facts about the semigroup associated with
\((\E,\F)\); see \cite[Sections~1.3--1.6]{FOT} for details.
For \(\alpha>0\), write
\[
 R_\alpha f=\int_0^\infty e^{-\alpha t}P_tf\dd t.
\]
Here \((P_t)_{t\ge0}\) is the
associated strongly continuous symmetric contraction semigroup on
\(L^2(X,\mu)\). For \(0\le f\in L^\infty(X,\mu)\),
choose \(f_n\in L^2(X,\mu)\) such that \(0\le f_n\uparrow f\)
\(\mu\)-a.e., and define
\[
 P_tf=\lim_{n\to\infty}P_tf_n.
\]
We then extend it to bounded signed functions by linearity. The following
properties hold for \(s,t\ge0\) and \(\alpha>0\). All equalities and
inequalities between functions are understood \(\mu\)-a.e.
\begin{enumerate}
 \item For \(f,g\in L^2(X,\mu)\),
 \[
  \begin{gathered}
  P_0=I,\qquad P_{t+s}=P_tP_s,\qquad
  \lim_{t\downarrow0}\|P_tf-f\|_2=0.
  \end{gathered}
 \]
 \item If $f,g\in L^2(X,\mu)$ or $f\in L^\infty(X,\mu), g\in L^1(X,\mu)$, $ \la P_tf,g\ra=\la f,P_tg\ra$.
 \item The semigroup is sub-Markovian and acts by positive contractions.
  \[
  \begin{gathered}
  0\le f\le1\Longrightarrow 0\le P_tf\le1,\qquad
  \|P_tf\|_p\le\|f\|_p\qquad(f\in L^p(X,\mu),\ p=1,2,\infty).
  \end{gathered}
 \]
 \item For \(f,g\in\F\), the shifted form is characterized by
 \begin{equation}\label{eq:semigroup-form}
  \E_\alpha(f,g)
  =\lim_{t\downarrow0}\frac1t\la f-e^{-\alpha t}P_tf,g\ra.
 \end{equation}
 \item For \(f\in L^2(X,\mu)\), the resolvent and the form
 \(\E_\alpha\) from \eqref{eq:shifted-form} satisfy
 \begin{equation}\label{eq:resolvent-variational}
  R_\alpha f\in\F,\qquad
  \E_\alpha(R_\alpha f,g)=\la f,g\ra
  \quad(g\in\F).
 \end{equation}
\end{enumerate}
The form is called \emph{stochastically complete} if \(P_t1=1\) \(\mu\)-almost everywhere for every \(t>0\). We list some characterizations of stochastic completeness.

\begin{lemma}\label{lem:resolvent-conservativeness}
The following statements are equivalent:
\begin{enumerate}
 \item The semigroup is stochastically complete.
 \item For one (equivalently, every) $\alpha>0$,
 $\alpha R_\alpha1=1$ $\mu$-a.e.
 \item For one (equivalently, every) $\alpha>0$,
 \[
  \alpha\int_XR_\alpha g\dd\mu=\int_Xg\dd\mu
  \qquad\text{for every }g\in L^1(X,\mu).
 \]
\end{enumerate}
\end{lemma}

\begin{proof}
Assume that the semigroup is stochastically complete. Then \(P_t1=1\) for every
\(t>0\), so the integral representation yields \(\alpha R_\alpha1=1\)
for every \(\alpha>0\).

Conversely, suppose that \(\alpha R_\alpha1=1\) for some \(\alpha>0\).
Fix \(s>0\). By the semigroup and sub-Markov properties,
\(P_t1=P_s(P_{t-s}1)\le P_s1\) for \(t\ge s\). Hence
\[
 \begin{aligned}
 1=\alpha R_\alpha1
 &\le\alpha\int_0^s e^{-\alpha t}\dd t
      +\alpha P_s1\int_s^\infty e^{-\alpha t}\dd t\\
 &=1-e^{-\alpha s}+e^{-\alpha s}P_s1\le1.
 \end{aligned}
\]
It follows that \(P_s1=1\) \(\mu\)-a.e. Since \(s>0\) was arbitrary,
stochastic completeness follows.

Finally, for each fixed $\alpha>0$, symmetry and Tonelli's theorem give
\[
 \alpha\int_XR_\alpha g\dd\mu
 =\int_Xg\,(\alpha R_\alpha1)\dd\mu
\]
for nonnegative $g\in L^1(X,\mu)$. Since $0\le\alpha R_\alpha1\le1$,
both integrals are finite, and the identity extends to signed $g$ by linearity.
The integral condition for all $g\in L^1(X,\mu)$
is equivalent to $\alpha R_\alpha1=1$ $\mu$-a.e., completing the proof.
\end{proof}

\section{Resolvent estimates and radial averaging}\label{sec:an-capacity}

\subsection{A capacitary estimate for the resolvent}

We use the shifted forms and capacities from
\eqref{eq:shifted-form}--\eqref{eq:capacity-definition-setting} to estimate truncations
of resolvent.

\begin{lemma}\label{lem:equilibrium}
Let \(K\subset X\) be a Borel set  with \(\Cap_0^{\E}(K)<\infty\), and let
\(\beta>0\). 
There exists a unique admissible \(h_{\beta,K}\in\F\) such that
\(\E_\beta(h_{\beta,K})=\Cap_\beta^{\E}(K)\).
Its quasi-continuous representative satisfies \(0\le\widetilde h_{\beta,K}\le1\)
q.e. on \(X\) and \(\widetilde h_{\beta,K}=1\) q.e. on \(K\). Moreover:
\begin{enumerate}
 \item\label{item:equilibrium-bound} If \(g\in\F\) and \(0\le g\le a\), then
 \(\E_\beta(h_{\beta,K},g)\le a\Cap_\beta^{\E}(K)\).
 \item\label{item:equilibrium-capacity-limit} As \(\beta\downarrow0\),
 \(\Cap_\beta^{\E}(K)\downarrow\Cap_0^{\E}(K)\).
\end{enumerate}
\end{lemma}

\begin{proof}
The admissible class in \eqref{eq:capacity-definition-setting} is
nonempty because \(\Cap_0^{\E}(K)<\infty\). It is convex and closed
in the Hilbert space \((\F,\E_\beta)\). Thus for any minimizing sequence $\{u_n\}$ of the admissible class in \eqref{eq:capacity-definition-setting}, we have
\begin{equation*}
      \begin{aligned}
                  \E_\beta(u_n-u_m)&=2\E_\beta(u_n)+2\E_\beta(u_m)-4\E_\beta\left(\frac{u_n+u_m}{2}\right)\\
                  &\leq 2\E_\beta(u_n)+2\E_\beta(u_m)-4\Cap_\beta^{\E}(K)\to 0.
      \end{aligned}
\end{equation*}
This implies $\{u_n\}$ is a Cauchy sequence in $(\F,\E_\beta)$.
Since the admissible class is closed, its limit $h_{\beta,K}\in\F$ is admissible and
satisfies $\E_\beta(h_{\beta,K})=\Cap_\beta^{\E}(K)$.
Applying the same identity to any two minimizers proves uniqueness.
Normal contraction and uniqueness then give
\(h_{\beta,K}=(0\vee h_{\beta,K})\wedge1\).
Together with admissibility, this implies \(0\le\widetilde h_{\beta,K}\le1\)
q.e. on \(X\) and \(\widetilde h_{\beta,K}=1\) q.e. on \(K\).
\begin{enumerate}
 \item For \(0\le g\le a\), the variation
 \(h_{\beta,K}+t(a h_{\beta,K}-g)\) is
 admissible for \(t\ge0\). The nonnegative right derivative of its
 energy at zero gives
 \[
  0\le\E_\beta(h_{\beta,K},a h_{\beta,K}-g)
   =a\Cap_\beta^{\E}(K)-\E_\beta(h_{\beta,K},g),
 \]
 proving assertion~(\ref{item:equilibrium-bound}).
 \item The map \(\beta\mapsto\Cap_\beta^{\E}(K)\) is nondecreasing,
 and for every \(\varepsilon>0\) we may choose an admissible
 \(u_\varepsilon\in\F\) with
 \(\E(u_\varepsilon)\le\Cap_0^{\E}(K)+\varepsilon\). By definition,
 \[
  \E_\beta(u_\varepsilon)
  =\E(u_\varepsilon)+\beta\|u_\varepsilon\|_2^2
  \ge\Cap_\beta^{\E}(K)\ge\Cap_0^{\E}(K).
 \]
 Keeping \(u_\varepsilon\) fixed and letting \(\beta\downarrow0\) gives
 \[
  \Cap_0^{\E}(K)\le\lim_{\beta\downarrow0}\Cap_\beta^{\E}(K)
  \le\E(u_\varepsilon)\le\Cap_0^{\E}(K)+\varepsilon.
 \]
 Since \(\varepsilon>0\) is arbitrary, assertion~(\ref{item:equilibrium-capacity-limit})
 follows.\qedhere
\end{enumerate}
\end{proof}

Fix $\lambda>0$. Let $f$ be a bounded nonnegative function of compact support with
$\int_X f\dd\mu=1$. Put
\begin{equation}\label{eq:an-resolvent-data}
 w=R_\lambda f,\qquad b=1-\lambda\int_Xw\dd\mu.
\end{equation}
Note that $b>0$ implies that the form is not stochastically complete.
\begin{lemma}\label{lem:an-threshold}
Let $w,b$ be as in \eqref{eq:an-resolvent-data}. Let $K\supset\supp f$ be a Borel set of finite capacity
and let $\eta\in\F$ satisfy $0\le\eta\le1$, $\widetilde\eta=0$ q.e. on $X\setminus K$, and
$\eta=1$ $\mu$-a.e. on $\supp f$. Then for every $\tau>0$,
\begin{equation}\label{eq:an-threshold}
 \E((w-\tau)_+,\eta)\ge b-\tau\Cap_0^{\E}(K).
\end{equation}
In particular, $\lambda b\le\|f\|_\infty\Cap_0^{\E}(K)$.
\end{lemma}

\begin{proof}
Put $q_\tau=w\wedge\tau$ and $z_\tau=(w-\tau)_+$. By the normal contraction property,
$q_\tau,z_\tau\in\F$. Substituting
$w=q_\tau+z_\tau$ into the resolvent equation with test function $\eta$, we obtain
\begin{equation}\label{eq:an-truncation-identity}
 \E(z_\tau,\eta)=1-\lambda\int_X z_\tau\eta\dd\mu-\E_\lambda(q_\tau,\eta).
\end{equation}
It remains to estimate $\E_\lambda(q_\tau,\eta)$.

For $\beta>0$, let $h_{\beta,K}$ be the equilibrium potential of $K$.
By Lemma~\ref{lem:equilibrium}, $\widetilde h_{\beta,K}\ge\widetilde\eta$ q.e.
Since $w=R_\lambda f$ with $f\ge0$, the semigroup property gives
\[
 e^{-\lambda t}P_tw=\int_t^\infty e^{-\lambda s}P_sf\dd s\le w.
\]
By positivity and the sub-Markov property of $P_t$, we therefore have
\[
 e^{-\lambda t}P_tq_\tau
 \le (e^{-\lambda t}P_tw)\wedge\tau
 \le w\wedge\tau=q_\tau,\qquad t>0.
\]
By \eqref{eq:semigroup-form}, $\E_\lambda(q_\tau,\phi)\ge0$ for every nonnegative
$\phi\in\F$.
Taking $\phi=h_{\beta,K}-\eta$, we obtain $\E_\lambda(q_\tau,\eta)\le\E_\lambda(q_\tau,h_{\beta,K})$. On
the other hand, $0\le q_\tau\le\tau$, so by Lemma~\ref{lem:equilibrium}(\ref{item:equilibrium-bound}) and symmetry,
\[
 \E(q_\tau,h_{\beta,K})\le\E_\beta(h_{\beta,K},q_\tau)\le\tau\Cap_\beta^{\E}(K).
\]
Substituting the two estimates into \eqref{eq:an-truncation-identity} and
using $0\le h_{\beta,K},\eta\le1$, we obtain
\begin{align*}
 \E(z_\tau,\eta)&\ge1-\lambda\int_X(z_\tau\eta+q_\tau h_{\beta,K})\dd\mu-\E(q_\tau,h_{\beta,K})\\
 &\ge1-\lambda\int_X w\dd\mu-\tau\Cap_\beta^{\E}(K)\\
 &=b-\tau\Cap_\beta^{\E}(K).
\end{align*}
Letting $\beta\downarrow0$ and using Lemma~\ref{lem:equilibrium}(\ref{item:equilibrium-capacity-limit}), we
obtain \eqref{eq:an-threshold}. Finally, take $\tau=\|f\|_\infty/\lambda$. Then $z_\tau=0$, so $0\ge
b-\frac{\|f\|_\infty}{\lambda}\Cap_0^{\E}(K)$.
\end{proof}

For $0<\tau<\|f\|_\infty/\lambda$, put
\[
 F_\tau(s)=\log\frac{s\vee\tau}{\tau},\qquad s\ge0.
\]
This Lipschitz function vanishes at $0$, so $F_\tau(w)\in\F\cap L^\infty$ and
$0\le F_\tau(\widetilde w)\le\log(\|f\|_\infty/(\lambda\tau))$ q.e.

\begin{lemma}\label{lem:an-logarithmic-cs}
Let $w$ be as in \eqref{eq:an-resolvent-data}, $0<\tau<\|f\|_\infty/\lambda$, and
$S\subseteq X\times X$ be symmetric and Borel. For every bounded $\eta\in\F$,
\begin{equation}\label{eq:an-weighted-cs}
 |\E_S((w-\tau)_+,\eta)|^2
 \le\E_S(w,F_\tau(w))\int_X\widetilde w\dd\Gamma_S(\eta).
\end{equation}
Moreover,
\begin{equation}\label{eq:an-exact-q}
 \begin{aligned}
 0\le\E_S(w,F_\tau(w))&\le\E(w,F_\tau(w))\le\log(\|f\|_\infty/(\lambda\tau)).
 \end{aligned}
\end{equation}
\end{lemma}

\begin{proof}
Put $z_\tau=(w-\tau)_+$. The chain rule and weighted Cauchy--Schwarz give
\[
 |\E^c(z_\tau,\eta)|^2
 \le\E^c(w,F_\tau(w))\int_X\widetilde w\dd\Gamma^c(\eta).
\]
For $a\ge d\ge0$, weighted Cauchy--Schwarz also gives
\begin{align*}
 |(a-\tau)_+-(d-\tau)_+|^2
 &\le\left(\int_d^a s\dd s\right)
       \left(\int_{d\vee\tau}^{a\vee\tau}\frac{\dd s}{s}\right)\\
 &=\frac{a+d}{2}(a-d)(F_\tau(a)-F_\tau(d)).
\end{align*}
By interchanging $a,d$, this holds for all nonnegative $a,d$. Together with Cauchy--Schwarz with
respect to $\tfrac12\ind_SJ$, this inequality with $a=\widetilde w(x)$ and $d=\widetilde w(y)$ gives
\begin{align*}
 &\left|\frac12\iint_S(\widetilde z_\tau(x)-\widetilde z_\tau(y))(\widetilde\eta(x)-\widetilde\eta(y))J(\dd x,\dd y)\right|^2\\
 &\quad\le\left[\frac12\iint_S(\widetilde w(x)-\widetilde w(y))
       (F_\tau(\widetilde w(x))-F_\tau(\widetilde w(y)))J(\dd x,\dd y)\right]\\
 &\qquad\quad\times\left[\frac12\iint_S\frac{\widetilde w(x)+\widetilde w(y)}2
       (\widetilde\eta(x)-\widetilde\eta(y))^2J(\dd x,\dd y)\right]\\
 &\quad=\bigl(\E_S(w,F_\tau(w))-\E^c(w,F_\tau(w))\bigr)
       \int_X\widetilde w\dd\bigl(\Gamma_S(\eta)-\Gamma^c(\eta)\bigr),
\end{align*}
where the equalities use the symmetry of $S$ and $J$ and the definition of
$\Gamma_S$. Applying the triangle inequality and
Cauchy--Schwarz to local energy measure and jump measure, we obtain
\begin{align*}
 |\E_S(z_\tau,\eta)|
 &\le\left[\E^c(w,F_\tau(w))\int_X\widetilde w\dd\Gamma^c(\eta)\right]^{1/2}\\
 &\quad+\left[\bigl(\E_S(w,F_\tau(w))-\E^c(w,F_\tau(w))\bigr)
       \int_X\widetilde w\dd\bigl(\Gamma_S(\eta)-\Gamma^c(\eta)\bigr)\right]^{1/2}\\
 &\le\left[\E_S(w,F_\tau(w))\int_X\widetilde w\dd\Gamma_S(\eta)\right]^{1/2}.
\end{align*}
Squaring proves \eqref{eq:an-weighted-cs}.

The chain rule and monotonicity of $F_\tau$ give
$0\le\E_S(w,F_\tau(w))\le\E(w,F_\tau(w))$. Testing
\eqref{eq:resolvent-variational} with $F_\tau(w)$, we obtain
\begin{align*}
 \E(w,F_\tau(w))
 &=\int_X fF_\tau(w)\dd\mu-\lambda\int_XwF_\tau(w)\dd\mu\\
 &\le\int_X fF_\tau(w)\dd\mu
 \le\log\frac{\|f\|_\infty}{\lambda\tau}.
\end{align*}
This proves \eqref{eq:an-exact-q}.
\end{proof}

\begin{proposition}\label{prop:an-logarithmic-lower}
Let $w,b$ be as in \eqref{eq:an-resolvent-data} with $b>0$, and let $K,\eta$
satisfy the hypotheses of Lemma~\ref{lem:an-threshold}. Then
\begin{equation*}
 \int_X\widetilde w\dd\Gamma(\eta)
 \ge\frac{b^2}{4\log(2\|f\|_\infty\Cap_0^{\E}(K)/(\lambda b))}.
\end{equation*}
\end{proposition}

\begin{proof}
By Lemma~\ref{lem:an-threshold}, we may take
$\tau=b/(2\Cap_0^{\E}(K))\le\|f\|_\infty/(2\lambda)$. This lemma and
Lemma~\ref{lem:an-logarithmic-cs} with $S=X\times X$ give
\[
 \frac{b^2}{4}\le|\E((w-\tau)_+,\eta)|^2
 \le\log\!\left(\frac{2\|f\|_\infty\Cap_0^{\E}(K)}{\lambda b}\right)
       \int_X\widetilde w\dd\Gamma(\eta).
\]
Since $\log(2\|f\|_\infty\Cap_0^{\E}(K)/(\lambda b))\geq \log 2$, dividing by this term 
proves the claim.
\end{proof}

\subsection{Integral estimates for radial cutoffs}\label{sec:common}
Assume \eqref{eq:radial-domain}. For $r>0$, put
\begin{equation}\label{eq:radial-cutoff}
 \eta_r=\chi_r\circ\rho,\qquad
 \chi_r(s)=\min\{1,(2-2s/r)_+\},\quad s\ge0.
\end{equation}
Then $\eta_r\in\F$, $0\le\eta_r\le1$, and $\eta_r$ equals $1$ on $B_{r/2}(\rho)$ and
vanishes outside $B_r(\rho)$. In particular,
\[
 V_r(\rho)\le\|\eta_{2r}\|_2^2<\infty,\qquad
 \Cap_0^{\E}(B_r(\rho))\le\E(\eta_{2r})<\infty.
\]
Since $\rho$ is bounded on each relatively compact open set $U$, a compactly
supported Lipschitz function agreeing with $\rho$ on $U$ shows that
$\rho\in\F_{\mathrm{loc}}$. We use \eqref{eq:energy-measure} for $\Gamma_S(\rho)$
whenever its jump part is locally finite. Under \eqref{eq:radial-capped},
\[
 \Gamma_{\le1}(\rho)\le(M_c+M_j/2)\mu.
\]

\begin{lemma}\label{lem:radial-overlap}
Let $\chi_r$ be as in \eqref{eq:radial-cutoff}. For $a,b\ge0$,
\begin{equation}\label{eq:radial-scalar-overlap}
 \int_0^\infty r|\chi_r(a)-\chi_r(b)|^2\dd r
 \le4\log2\,|a-b|^2.
\end{equation}
If $\Gamma_S(\rho)\le M_0\mu$ for a symmetric Borel set $S\subseteq X\times X$,
then for every nonnegative measurable function $w$,
\begin{equation}\label{eq:radial-weighted-overlap}
 \int_0^\infty r\left(\int_Xw\dd\Gamma_S(\eta_r)\right)\dd r
 \le4\log2\int_Xw\dd\Gamma_S(\rho)
 \le4M_0\log2\int_Xw\dd\mu.
\end{equation}
\end{lemma}

\begin{proof}
For $a\ge b$, since
$|\chi_r(a)-\chi_r(b)|=(2/r)\int_b^a\ind_{\{s<r<2s\}}\dd s$, applying Cauchy--Schwarz and Tonelli's theorem to obtain
\[
 \int_0^\infty r|\chi_r(a)-\chi_r(b)|^2\dd r
 \le4(a-b)\int_b^a\left(\int_s^{2s}\frac{\dd r}{r}\right)\dd s
 =4\log2\,(a-b)^2.
\]
This proves \eqref{eq:radial-scalar-overlap}.

The jointly measurable choice $\chi'_r(s)=-(2/r)\ind_{\{r/2<s<r\}}$ satisfies
$\int_0^\infty r|\chi'_r(s)|^2\dd r=4\log2$ for $s>0$. The chain rule and the
level-set property in Section~\ref{sec:setting} yield
\[
 \int_0^\infty r\int_Xw\dd\Gamma^c(\eta_r)\dd r
 =4\log2\int_Xw\dd\Gamma^c(\rho).
\]
For the jump part, \eqref{eq:radial-scalar-overlap} and Tonelli's theorem give
\begin{align*}
 &\frac12\iint_S w(x)\left(\int_0^\infty
 r|\chi_r(\rho(x))-\chi_r(\rho(y))|^2\dd r\right)J(\dd x,\dd y)\\
 &\qquad\le2\log2\iint_Sw(x)|\rho(x)-\rho(y)|^2J(\dd x,\dd y).
\end{align*}
Adding the local energy and jump estimates and using \eqref{eq:energy-measure} proves the
first inequality in \eqref{eq:radial-weighted-overlap}; the assumed bound on
$\Gamma_S(\rho)$ gives the second.
\end{proof}

\section{Proofs of the capacity and volume growth criteria}\label{sec:perturbation}
\subsection{Capacity and volume growth criteria} We use the following bounded-jump perturbation result; for jump process, see
\cite{MU,GHM}. 

\begin{proposition}\label{prop:bounded-perturbation}
Let $J_b\le J$ be a symmetric measure such that, for some finite $L$,


\begin{equation*}
 \int_XJ_b(\dd x,\dd y)\le L\mu(dx).
\end{equation*}
For $u,v\in\F$, put
\[
 \E_b(u,v)=\frac12\iint(\widetilde u(x)-\widetilde u(y))(\widetilde v(x)-\widetilde v(y))J_b(\dd x,\dd y),
\]
and set $\E^\prime=\E-\E_b$.
Then $(\E^\prime,\F)$ is a regular Dirichlet form with zero killing measure.
Stochastic completeness of $(\E^\prime,\F)$ is equivalent to that of $(\E,\F)$. The norms induced by
$u\mapsto\E^\prime(u)+\|u\|_2^2$ and $\E_1$ are equivalent, and the two forms have the same
polar sets.


\end{proposition}

\begin{proof}
Both marginals of $J_b$ are bounded by $L\mu$, so $\E_b$ extends to a bounded form
on $L^2(X,\mu)$ satisfying $\E_b(u)\le2L\|u\|_2^2$. Hence
\[
 \E^\prime(u)+\|u\|_2^2\le\E_1(u)\le(1+2L)(\E^\prime(u)+\|u\|_2^2),\qquad u\in\F.
\]
$\E^\prime$ is Markovian. The norm equivalence gives
closedness and a common regular core, so $(\E^\prime,\F)$ is regular. It also implies
that the two forms have identical polar sets.

Let $B$ be the bounded self-adjoint operator associated with $\E_b$. For
$u\in L^1\cap L^2$, the marginal bound and symmetry identify
\[
 Bu\,\mu(dx)=\int_X(u(x)-u(y))J_b(\dd x,\dd y),
 \qquad \|Bu\|_1\le2L\|u\|_1,
\]
and give $\int_XBu\dd\mu=0$. Let $R_\lambda^\prime $ be the resolvent of $(\E^\prime,\F)$.
For $\lambda>0$ and $0\le f\in L^1\cap L^2$, the functions $w=R_\lambda f$ and
$w^\prime=R_\lambda^\prime f$ belong to $L^1\cap L^2$. By \eqref{eq:resolvent-variational},
\[
 w=R_\lambda^\prime (f-Bw),\qquad w^\prime=R_\lambda(f+Bw^\prime).
\]
Assume that $(\E^\prime,\F)$ is stochastically complete. Then
\[
 \lambda\int_Xw\dd\mu
 =\lambda\int_XR_\lambda^\prime(f-Bw)\dd\mu
 =\int_X(f-Bw)\dd\mu
 =\int_Xf\dd\mu.
\]
Here the second equality follows from Lemma~\ref{lem:resolvent-conservativeness} and the last from $\int_XBw\dd\mu=0$.
By density of $L^1\cap L^2$ in $L^1$, the same lemma proves stochastic completeness of
$(\E,\F)$. The converse follows from the second resolvent identity by the same
argument.
\end{proof}


\begin{theorem}\label{thm:an-capacity}
Let $X$ be a second-countable locally compact Hausdorff space,
$\mu$ a nonzero Radon measure on $X$ with full support, and
$(\E,\F)$ a symmetric regular Dirichlet form on $L^2(X,\mu)$
with zero killing measure. Assume \eqref{eq:radial-domain}
and \eqref{eq:radial-capped}.  If


\begin{equation}\label{eq:truncated-capacity-condition}
 \int_1^\infty\frac{r\dd r}{\log(e+\Cap_0^{\E_{\le1}}(B_r(\rho)))}=\infty,
\end{equation}
then $(\E,\F)$ is stochastically complete.
\end{theorem}


\begin{proof}
Apply Proposition~\ref{prop:bounded-perturbation} with
$J_b=\ind_{\{|\rho(x)-\rho(y)|>1\}}J$. By \eqref{eq:radial-capped}, its marginal is bounded
by $M_j\mu$, so it suffices to prove stochastic completeness of $(\E_{\le1},\F)$.

Suppose otherwise. Fix $\lambda>0$ and denote its resolvent by $R_\lambda^{\le1}$.
By Section~\ref{subsec:semigroup} and inner regularity, choose a compact set $K_0$
of positive measure with $\int_{K_0}(1-\lambda R_\lambda^{\le1}1)\dd\mu>0$.
Put $f=\ind_{K_0}/\mu(K_0)$ and
\[
 w=R_\lambda^{\le1}f,\qquad b=1-\lambda\int_Xw\dd\mu>0.
\]
Choose $r_0\ge1$ such that $\supp f\subset B_{r/2}(\rho)$ for $r\ge r_0$, and apply
Proposition~\ref{prop:an-logarithmic-lower} with $K=B_r(\rho)$ and $\eta=\eta_r$ to the
truncated form. Lemma~\ref{lem:an-threshold} gives
$\|f\|_\infty\Cap_0^{\E_{\le1}}(B_r(\rho))\ge\lambda b$. Together with Lemma~\ref{lem:radial-overlap} and
$\Gamma_{\le1}(\rho)\le(M_c+M_j/2)\mu$, this yields


\begin{equation*}
 \begin{aligned}
 \frac{b^2}{4}\int_{r_0}^\infty
 \frac{r\dd r}{\log(2\|f\|_\infty\Cap_0^{\E_{\le1}}(B_r(\rho))/(\lambda b))}
 &\le\int_0^\infty r\left(\int_X\widetilde w\dd\Gamma_{\le1}(\eta_r)\right)\dd r\\
 &\le4\log2\,(M_c+M_j/2)\|w\|_1<\infty.
 \end{aligned}
\end{equation*}
The denominator on the left is bounded by a constant times
$\log(e+\Cap_0^{\E_{\le1}}(B_r(\rho)))$, contradicting \eqref{eq:truncated-capacity-condition}.
\end{proof}

\begin{proof}[Proof of Theorem~\ref{thm:full-capacity}]
The two capacities have the same admissible class, and
$\E_{\le1}(u)\le\E(u)$ for every $u\in\F$. Hence
\[
 \Cap_0^{\E_{\le1}}(B_r(\rho))\le\Cap_0^{\E}(B_r(\rho)),\qquad r>0.
\]
It follows that \eqref{eq:an-capacity-condition} implies
\eqref{eq:truncated-capacity-condition}. Theorem~\ref{thm:an-capacity}
therefore yields stochastic completeness of $(\E,\F)$.
\end{proof}
 
\begin{lemma}\label{lem:capacity-volume}
Assume \eqref{eq:radial-domain} and \eqref{eq:radial-capped}. Then
\[
 \Cap_0^{\E_{\le1}}(B_r(\rho))\le\frac{M_c+M_j}{r^2}V_{2r}(\rho),\qquad r>0.
\]
\end{lemma}

\begin{proof}
The cutoff $\eta_{2r}$ belongs to $\F$, equals $1$ on $B_r(\rho)$,
vanishes outside $B_{2r}(\rho)$ and has radial Lipschitz constant $1/r$.
If its values differ at two endpoints, at least one endpoint lies in
$B_{2r}(\rho)$. Admissibility, the chain rule, symmetry of $J$ and
\eqref{eq:radial-capped} therefore give


\begin{align*}
 \Cap_0^{\E_{\le1}}(B_r(\rho))
 &\le\frac{\Gamma^c(\rho)(B_{2r}(\rho))}{r^2}
 +\frac1{r^2}\iint_{\substack{B_{2r}(\rho)\times X\\|\rho(x)-\rho(y)|\le1}}
       |\rho(x)-\rho(y)|^2J(\dd x,\dd y)\\
 &\le\frac{M_c+M_j}{r^2}V_{2r}(\rho).
\end{align*}
\end{proof}


\begin{proof}[Proof of Corollary~\ref{cor:volume}]
For $r\ge1$, Lemma~\ref{lem:capacity-volume} gives
$\log(e+\Cap_0^{\E_{\le1}}(B_r(\rho)))\le C\log(e+V_{2r}(\rho))$. The substitution $s=2r$ shows that
\eqref{eq:volume-condition} implies \eqref{eq:truncated-capacity-condition}, so
Theorem~\ref{thm:an-capacity} applies.
\end{proof}


\subsection{Application to the weighted graph}
Gu, Hao, Huang and Sun \cite[Theorem~1.1]{GHHS} used flow decomposition to
establish a capacity-to-infinity criterion for stochastic completeness of infinite,
connected, locally finite weighted graphs equipped with a complete intrinsic path
metric. In this paper, we give another independent proof of their theorem.

Let $X$ be a nonempty countable discrete space, with symmetric weights
$b(x,y)\ge0$, $b(x,x)=0$, and $\sum_yb(x,y)<\infty$ for every $x\in X$.
Let $\mu:X\to(0,\infty)$ be the vertex measure. Then we call $(X,b,\mu)$ a weighted graph.
On $L^2(X,\mu)=\ell^2(X,\mu)$, consider the Dirichlet form


\[
 \E(u)=\frac12\sum_{x,y\in X}b(x,y)(u(x)-u(y))^2,
\]
with domain $\F$ the closure of finitely supported functions in the norm induced by
$\E_1$.


\begin{theorem}\label{thm:graph-capacity}
Let $(X,b,\mu)$ be a weighted graph, and let $(\E,\F)$ be the
Dirichlet form defined above. Suppose that there exists a function
$\rho:X\to[0,\infty)$ with finite sublevel sets such that, for some
finite constant $M_j\ge0$,
\[
 \sum_yb(x,y)(1\wedge|\rho(x)-\rho(y)|^2)\le M_j\mu(x),\qquad x\in X.
\]
If
\[
 \int_1^\infty\frac{r\dd r}{\log(e+\Cap_0^{\E}(B_r(\rho)))}=\infty,
\]
then the semigroup associated with $\E$ is stochastically complete.
\end{theorem}


\begin{proof}
Every radial cutoff $\chi\circ\rho$ with $\chi\in\Lip_c([0,\infty))$ has finite
support, so \eqref{eq:radial-domain} holds. The form has no strongly local part,
and its jump measure has weights $b(x,y)$; hence the assumed bound is exactly
\eqref{eq:radial-capped} with $M_c=0$. Theorem~\ref{thm:full-capacity} proves the
assertion.
\end{proof}

\subsection{Discussion and examples}

The following two examples compare the full and truncated capacity criteria and
illustrate the role of \eqref{eq:radial-capped}.

\begin{example}\label{ex:truncated-capacity}
There is a transient weighted graph and a radial function $\rho$ satisfying
\eqref{eq:radial-domain} and \eqref{eq:radial-capped} for which
\eqref{eq:truncated-capacity-condition} holds, but neither
\eqref{eq:an-capacity-condition} nor \eqref{eq:volume-condition} holds.

On $X=\mathbb N_0$, for $n\in\mathbb N_0$, set
\[
 \begin{aligned}
  b(n,n+1)=b(n+1,n)&=(n+1)^2,\\
  b(n,n+2)=b(n+2,n)&=\exp((n+1)^3),
 \end{aligned}
\]
and let all other weights be zero. Take $\rho(n)=n$ and
\[
 \mu(n)=\sum_{k\in\mathbb N_0}b(n,k)|n-k|^2.
\]
Then $d(n,k)=|n-k|$ is intrinsic and
\eqref{eq:radial-capped} holds with $M_c=0$, $M_j=1$. All radial cutoffs have finite
support.

For $r>0$, set $m=\lceil r\rceil-1$, so that $B_r(\rho)=\{0,\ldots,m\}$.
The truncated form contains only nearest-neighbor edges.
Since $\mu(n)\ge1$ and $u\in\F\subset L^2(X,\mu)$, we have $u(n)\to0$ as
$n\to\infty$. For $N\ge m$, we have
\[
 \begin{aligned}
  |u(m)-u(N+1)|^2
  &\le\left(\sum_{n=m}^N b(n,n+1)|u(n)-u(n+1)|^2\right)
       \left(\sum_{n=m}^N b(n,n+1)^{-1}\right)\\
  &\le\E_{\le1}(u)\sum_{n=m}^N b(n,n+1)^{-1}.
 \end{aligned}
\]
Letting $N\to\infty$ and using $u(m)\ge1$ for admissible $u$, we obtain
\[
 1\le|u(m)|^2\le\E_{\le1}(u)\sum_{n=m}^\infty b(n,n+1)^{-1}.
\]
Conversely, for $N\ge m$, a cutoff equal to $1$ on $B_r(\rho)$ and zero on
$\{N+1,N+2,\ldots\}$ whose decreases along edges $(n,n+1)$, $m\le n\le N$,
are proportional to $b(n,n+1)^{-1}$ has energy
$(\sum_{n=m}^Nb(n,n+1)^{-1})^{-1}$. Letting $N\to\infty$ gives
\[
 \Cap_0^{\E_{\le1}}(B_r(\rho))=\left(\sum_{n=m}^\infty b(n,n+1)^{-1}\right)^{-1}\asymp m+1.
\]
Finite resistance makes the truncated form transient; energy domination gives
transience of the original form on the same domain.

Applying the same lower-bound argument along the path $m,m+2,\ldots$, we obtain


\[
 \Cap_0^{\E}(B_r(\rho))\ge\left(\sum_{k=0}^\infty b(m+2k,m+2k+2)^{-1}\right)^{-1}
 \ge C^{-1}e^{(m+1)^3}.
\]
Also $V_r(\rho)\ge\mu(m)\ge4e^{(m+1)^3}$ and $m\asymp r$ as $r\to\infty$.
Thus the full-capacity and volume integrals converge, whereas the truncated-capacity
integral diverges. Theorem~\ref{thm:an-capacity} proves stochastic completeness,
which also follows directly from the bounded total jump rates.
\end{example}


\begin{example}\label{ex:radial-domain}
In Theorem~\ref{thm:full-capacity}, the bounds in \eqref{eq:radial-capped}
cannot be replaced by mere absolute continuity with respect to $\mu$.
On $X=\mathbb R$, consider


\[
 \mu(dx)=\frac{dx}{1+x^2},\qquad
 \E(u)=\frac12\int_{\mathbb R}(1+x^2)|u'(x)|^2\dd x,
\]
with domain $\F$ the closure of $C_c^\infty(\mathbb R)$ in the norm induced by $\E_1$.
Take $\rho(x)=|x|$. Every radial cutoff is compactly supported and has finite
energy, so \eqref{eq:radial-domain} holds. This form has $J=0$ and zero killing
measure, and
\[
 \Gamma^c(\rho)\ll\mu,\qquad
 \frac{\dd\Gamma^c(\rho)}{\dd\mu}(x)=\frac{(1+x^2)^2}{2}.
\]
Their densities are smooth and locally bounded. Thus both measures in \eqref{eq:radial-capped} are absolutely continuous with
respect to $\mu$.

Put $I=(-\pi/2,\pi/2)$. Under $y=\arctan x$ and $v(y)=u(\tan y)$, the measure
becomes $dy$ and the form becomes
\[
 \frac12\int_I|v'(y)|^2\dd y,\qquad v\in H_0^1(I).
\]
Its associated process is Brownian motion killed upon exiting $I$;
see \cite[Example~4.5.1]{FOT}.
For $r>0$, the change of variables $y=\arctan x$ maps
$B_r(\rho)=(-r,r)$ onto $(-\arctan r,\arctan r)$. The equilibrium potential equals $1$ on $(-\arctan r,\arctan r)$
and is linear on $\left(-\pi/2, \arctan -r\right)\cup\left(\arctan r,\pi/2\right)$, vanishing at $\pm\pi/2$. So
\[
 \Cap_0^{\E}(B_r(\rho))
 =\frac1{\pi/2-\arctan r}\sim r\qquad(r\to\infty).
\]
Hence \eqref{eq:an-capacity-condition} holds. The volume condition
\eqref{eq:volume-condition} also holds since $V_r(\rho)=2\arctan r\le\pi$.
Nevertheless, the lifetime is finite almost surely, so stochastic completeness
fails. Thus absolute continuity, even with smooth locally bounded densities,
does not suffice for the conclusion of Theorem~\ref{thm:full-capacity}.
\end{example}

\raggedbottom
\section*{Acknowledgments}
Yanlong Ding, Shiping Liu and Chiyu Zhou were supported by the Scientific Research
Innovation Capability Support Project for Young Faculty (Grant No. SRICSPYF-ZY2025160)
and the National Natural Science Foundation of China (Grant No. 12431004). Xueping Huang
was supported by the National Natural Science Foundation of China (Grant Nos. 11601238 and 12371206).
\begingroup
\bibliographystyle{abbrv}
\bibliography{main_stochastic}
\endgroup
\end{document}